\pdfoutput=1
\documentclass[hidelinks]{siamart251216}
\usepackage{amssymb,mathtools,booktabs,graphicx,xcolor}
\numberwithin{equation}{section}
\numberwithin{theorem}{section}
\newsiamremark{remark}{Remark}

\allowdisplaybreaks[1]
\newcommand{\R}{\mathbb R}
\newcommand{\Z}{\mathbb Z}
\newcommand{\Sphere}{\mathbb S^2}
\newcommand{\dd}{\,\mathrm d}
\newcommand{\eps}{\varepsilon}
\newcommand{\norm}[1]{\lVert #1\rVert}
\newcommand{\e}[2]{#1\!\times\!10^{#2}}
\newcommand{\fig}[2]{\includegraphics[width=#1\linewidth]{#2.pdf}}
\newcommand{\codeurl}{https://github.com/mathcliu/lowrank-collision}
\newcommand{\codestatement}{\ifx\codeurl\empty
 An implementation of the collision operator with its tests will be made publicly available.\else
 An implementation of the collision operator with its tests is available at \url{\codeurl}.\fi}
\newcommand{\TheTitle}{A low-rank fast spectral method for the Boltzmann equation with general collision kernels}
\headers{Low-rank fast spectral method for the Boltzmann equation}{C. Liu}
\title{\TheTitle\thanks{\textbf{Funding:} This work was supported by the National Natural Science Foundation of China (grants 12472287 and 12588301)
and the Beijing Natural Science Foundation (grant Z230003). \textbf{Code:} \codestatement}}
\author{Chang Liu\thanks{Institute of Applied Physics and Computational Mathematics, Beijing, China (\email{liuchang@iapcm.ac.cn}).}}
\begin{document}
\maketitle
\begin{abstract}
The collision operator is the computational bottleneck in deterministic simulations of the Boltzmann
equation. Fast spectral methods reduce it to convolutions by separating the collision kernel into products. For general
scattering laws these products have been generated by quadrature, and their number grows with the
resolution of the velocity grid. This growth is not intrinsic. After cancellation of grazing
collisions, the scattering law enters only through a function of two scalar variables, and the number of products required is
the separation rank of this function. For homogeneous non-cutoff kernels, including those of all inverse-power-law potentials, it is
proved that a relative error $\varepsilon$, uniform on the unbounded domain, is attained with rank
$p=O(\log^2(1/\varepsilon))$, independently of the velocity grid. The singular values of the discretized kernel decay root-exponentially, also for variable hard and soft sphere models, and
the error of the collision operator is estimated in terms of the rank. The resulting method
evaluates the operator in $O(pMN^3\log N)$ operations for $N^3$ velocity nodes and $M$ directions. It retains the
convolution structure and requires only one singular value decomposition of a small matrix.
For shock distributions, ranks of six to ten meet the tolerance of 32 to 64 quadrature
nodes, so that the gain grows as the velocity grid is refined, and complete flow computations are accelerated by factors of four to eight with a
compression error far below the other discretization errors. Results for the Lennard-Jones
collision operator indicate that low rank persists beyond the kernels covered by the theory.
\end{abstract}
\section{Introduction}\label{sec:intro}
The Boltzmann equation is the fundamental model for gases far from thermodynamic equilibrium, from
hypersonic shock layers to microscale flows. Its numerical solution is dominated by the collision
operator, a quadratic five-dimensional integral that has to be evaluated at every point of physical
space and in every time step or iteration. For interaction potentials of infinite range the
difficulty is compounded by a nonintegrable singularity of the differential cross-section at grazing
collisions. Deterministic methods for this equation are surveyed in \cite{DP}.

Fourier spectral methods \cite{PR} represent the collision operator as a weighted convolution of the Fourier
coefficients of the distribution function. They are spectrally accurate, but direct summation with $N$ modes per
velocity coordinate requires $O(N^6)$ operations. The weight, which couples two frequency variables, prevents the use of the fast Fourier transform (FFT).
The development of fast methods can therefore be viewed as a search for separated
representations of this weight, in which every product reduces to ordinary convolutions and the
number of products determines the cost.

The first such representations exploit a product structure of the collision kernel itself. Bobylev
and Rjasanow \cite{BR} used the Carleman representation to separate the convolutions for hard spheres. Mouhot and Pareschi
\cite{MP} placed this idea in a general framework. If the kernel is a product of one function of
each Carleman radius, as for hard spheres in three dimensions, a quadrature with $M$ directions yields a spectral method of complexity
$O(MN^3\log N)$, whose performance was demonstrated in \cite{FMP}. Wu et al.\
\cite{Wu} extended this class by separable model kernels with parameters fitted to transport
coefficients and thus made the approach applicable to realistic gas flows. The optimal complexity is
retained at the price of replacing the scattering law.

A second group of methods restores generality by quadrature. If the kernel does not factor, one of
the variables is discretized, and every quadrature node contributes one separated term. This principle underlies the
treatment of general intermolecular potentials with an angular cutoff by Wu et al.\ \cite{WZRZ,WLZR}, the method of Gamba et
al.\ \cite{Gamba} for general collision kernels, its extension to non-cutoff kernels by Hu and Qi
\cite{HQ}, and the method of Yin, Cai and Wang \cite{YCW} for the linearized operator. In all of them the number of radial terms is dictated by the oscillation of the Fourier factors. In order to resolve all modes it has to
grow in proportion to $N$, so that the complexity increases to $O(MN^4\log N)$, or $O(N^4\log N)$ in the linearized case. Generality and optimal complexity thus appear to exclude each
other.

This raises the question of how many separated terms a given scattering law actually requires. The
potential of more economical decompositions was recognized early. Filbet, Mouhot and Pareschi
\cite{FMP} mention the singular value decomposition (SVD) and separated representations, but leave open
how the structure of the scheme can be retained. Alekseenko, Nguyen and Wood \cite{ANW} truncated the
spectral decomposition of the complete kernel of a discontinuous Galerkin discretization and observed, for hard spheres and a tolerance
of $10^{-3}$, an increase from 1165 modes on a $15^3$ grid to 11300 modes on a $33^3$ grid. Jaiswal, Alexeenko and Hu \cite{JAH} applied the SVD to the
products of the spatial basis functions of a discontinuous Galerkin method, whereas the radial quadrature retained $O(N)$ nodes. To our knowledge, no bound on the
separation rank of a physical collision kernel has been available. The question differs from the low-rank
approximation of the distribution function \cite{EHZ,HCG}, whose rank depends on the solution.

The present paper answers this question for a broad class of scattering laws and shows that generality and optimal
complexity are compatible. The key observation is that the oscillation and the scattering law can be treated separately. In the Carleman variables, and after cancellation of grazing collisions, the
law enters only through a kernel $K(r,t)$ of two radii, the lengths of the orthogonal
velocity differences between the pre- and post-collisional states. We refer to $K$ as the radial kernel. The Fourier factors still require $O(N)$
radial nodes for their integration, but the coupling between the two radii is of low rank. For homogeneous non-cutoff
kernels $B=g^\gamma b(\theta)$, where $g$ is the relative speed and $b$ has an algebraic singularity at deflection angle $\theta=0$, we prove that
\begin{equation}\label{eq:main}
 \Big|K(r,t)-\sum_{j=1}^{p}u_j(r)v_j(t)\Big|\le\eps K(r,t)
 \quad\text{for all }r,t\ge0,\qquad
 p\le C_B\Big(1+\log\frac1\eps\Big)^2 ,
\end{equation}
with a constant that depends only on $\gamma$ and $b$. The class contains the exact scattering laws of all inverse-power-law (IPL)
potentials $U(d)=\kappa d^{-s}$ with $s>1$. The difficulty of the proof lies in the fact that $K$ is neither
smooth at the origin nor decaying along the axes. We separate two
axial traces that persist at the opposite ends of the radial ratio $r/t$ and show that the remainder is
holomorphic in a strip in the variable $\log(r/t)$ and decays exponentially. Its truncated Fourier
series yields the separated terms, in the spirit of approximations by exponential sums \cite{BM}.

The estimate \eqref{eq:main} implies that the singular values of every weighted radial matrix decay
root-exponentially, independently of the quadrature nodes, the truncation radius and the velocity grid. The same decay is established for the cutoff
kernels of variable hard and soft sphere models by a modified argument. Error estimates for the collision multiplier
transfer these results to the collision operator and lead to a bound that is explicit in the rank. The
resulting method evaluates the collision operator in $O(pMN^3\log N)$ operations. It differs from a direct radial quadrature only in a small matrix that is factorized once by the SVD, independently of the distribution function, while the cancellation of grazing collisions, the direction quadrature and the convolution
structure remain unchanged.

Section~\ref{sec:ipl} introduces the radial
kernel and the spectral discretization, and section~\ref{sec:rank} establishes the
separation theorem. The method, with a precomputation that extends to potentials with an attractive well, is described in section~\ref{sec:method}
and analyzed in section~\ref{sec:error}. Numerical experiments follow in sections~\ref{sec:hom} and \ref{sec:flows} and in the supplementary material.
\section{Mathematical formulation}\label{sec:ipl}
This section rewrites the collision operator in a form in which the scattering law is contained in a kernel
of two radii. The grazing singularity is isolated explicitly and then
removed by cancellation between gain and loss.

\subsection{The collision operator}
Let $f=f(X,v,\tau)$ be the number density in phase space. In the absence
of external forces the Boltzmann equation reads
\begin{equation}\label{eq:bzm}
 \partial_\tau f+v\cdot\nabla_X f=Q(f,f),\qquad
 Q(f,f)(v)=\int_{\R^3}\int_{\Sphere}B(g,\theta)
  (f'f_*'-ff_*)\dd\sigma\dd v_* ,
\end{equation}
where $g=|v-v_*|$, $\cos\theta=\sigma\cdot(v-v_*)/g$ and
$v',v_*'=(v+v_*\pm g\sigma)/2$, with the plus sign for $v'$.
Because of the singularity of $B$ at $\theta=0$ the separate gain and loss integrals generally diverge, and the
integral is understood as the limit $\delta\downarrow0$ of the integral over $\theta\geq\delta$. We consider homogeneous
non-cutoff kernels
\begin{equation}\label{eq:class}
 B(g,\theta)=g^\gamma b(\theta),\qquad D(\theta)=\sin^{2+\nu}(\theta/2)\,b(\theta),\qquad
 \beta=\gamma+1+\nu,
\end{equation}
where $0<\nu<2$, $0<\beta<3$, and $D$ is positive and real analytic on $[0,\pi]$ and locally even about $\pi$. The exponents $\gamma$ and $\nu$ are independent. The class contains the
model kernels $b\propto\sin^{-2-\nu}(\theta/2)$ as well as the scattering laws of repulsive power-law potentials, which are discussed next.
Cutoff kernels are treated in section~\ref{sec:cutoff}.

\subsection{Inverse-power-law potentials}

For identical particles of mass $m_0$ interacting through the IPL potential
$U(d)=\kappa d^{-s}$, $\kappa>0$, fix $1<s<\infty$ and put
\begin{equation}\label{eq:exps}
 \nu=2/s,\qquad \gamma=1-2\nu,\qquad \beta=2-\nu,\qquad
 a=(4\kappa/(m_0g^2))^{1/s}.
\end{equation}
Here $s$ is the exponent of the potential, so that the force scales
as $d^{-s-1}$. For impact parameter $\ell$ and distance of closest approach
$d_0$, conservation of energy and angular momentum gives
\[
 1-\ell^2/d_0^2-(a/d_0)^s=0,\qquad
 \theta=\pi-2\int_{d_0}^{\infty}
 \frac{\ell\dd d}{d^2\sqrt{1-\ell^2/d^2-(a/d)^s}} .
\]
This is the classical central-force scattering representation
\cite{Jang}. Set $z=(a/d_0)^s$ and $\sin u=d_0/d$. Then
\begin{align}
 P(z)&=\ell/a=\sqrt{1-z}\,z^{-1/s},&
 \Theta(z)&=\pi-2\sqrt{1-z}\,I(z),\label{eq:def}\\
 I(z)&=\int_0^{\pi/2}(1+zH(u))^{-1/2}\dd u,&
 H(u)&=\frac{\sin^2u-\sin^s u}{\cos^2u}.\nonumber
\end{align}
The value $H(\pi/2)=(s-2)/2$ is assigned by continuity.
Since $1+H=(1-\sin^s u)/\cos^2 u>0$ including its limiting value, also $1+zH=(1-z)+z(1+H)>0$ for $0\le z\le1$, and
$I$ is holomorphic in a complex neighborhood of $[0,1]$. Differentiation gives
\begin{equation}\label{eq:der}
 \Theta'(z)=\frac{1}{\sqrt{1-z}}\int_0^{\pi/2}
 \frac{1+H(u)}{(1+zH(u))^{3/2}}\dd u>0,\quad 0\le z<1 .
\end{equation}
The change of variables from incident area to solid angle gives
$B_{\rm dim}=ga^2 b_0(\theta)$, where
\begin{equation}\label{eq:angular}
 b_0(\Theta(z))=\frac{P(z)|P'(z)|}{\sin\Theta(z)\,\Theta'(z)}
 =\frac{z^{-1-\nu}[\nu(1-z)+z]}{2\sin\Theta(z)\,\Theta'(z)} .
\end{equation}
We absorb the dimensional scale into the time unit and use
$B=g^\gamma b(\theta)$ with $b=b_0/A_2$, where
$A_2=2\pi\int_0^\pi[1-P_2(\cos\theta)]b_0(\theta)\sin\theta\dd\theta$
and $P_2(y)=(3y^2-1)/2$. The factor $1-P_2$ makes $A_2$
finite for $0<\nu<2$.

Near $\theta=0$ the function $b$ behaves like $\theta^{-2-\nu}$ and is not integrable on the sphere. The following lemma shows
that this singularity is the only one, so that IPL potentials belong to the class \eqref{eq:class}.

\begin{lemma}[Angular regularity]\label{lem:angular}
The function $D(\theta)=\sin^{2+\nu}(\theta/2)b(\theta)$ has a positive
real-analytic extension to $[0,\pi]$. It is even about $\pi$ locally. For
$A=\Theta'(0)$ its endpoint values are
\begin{equation}\label{eq:axes}
 a_0=D(0)=\frac{\nu A^\nu}{2^{3+\nu}A_2},\qquad
 a_\pi=D(\pi)=\frac{1}{4I(1)^2 A_2}.
\end{equation}
\end{lemma}
\begin{proof}
The interior and the two endpoints are treated separately. In the interior the assertion follows by analytic inversion of
\eqref{eq:def} using \eqref{eq:der}. Near zero the inverse
$z(\theta)=\theta/A+O(\theta^2)$ is analytic. In \eqref{eq:angular} the
fractional powers combine into
$[\sin(\theta/2)/z(\theta)]^{1+\nu}$ times the regular factor
$\sin(\theta/2)/\sin\theta$ and the remaining analytic terms. The first
ratio has a positive limit, which fixes a local holomorphic branch.
At the opposite endpoint set $w=\sqrt{1-z}$ and
$J(w)=2wI(1-w^2)=\pi-\theta$. The map $J$ is odd analytic with
$J'(0)=2I(1)>0$ and $\Theta'(z)=J'(w)/(2w)$. The apparent singularity
is removable because $w/\sin J(w)$ extends to an even analytic function.
Substitution gives \eqref{eq:axes}. Positivity and compactness now give
uniform upper and lower bounds for $D$.
\end{proof}

\subsection{Carleman representation and cancellation of grazing collisions}
The singular factor is compensated in the Carleman variables, which are sketched in Figure~\ref{fig:kernel}(a). Let $x=v'-v=re$ and $y=v_*'-v=t\omega$ with $e\in\Sphere$ and $\omega$ in the unit
circle $S_e^1$ of $e^\perp$. Then $x+y=v_*-v$, $x\cdot y=0$, $g^2=r^2+t^2$ and
$\theta=2\arctan(r/t)$. Define the radial kernel
\begin{equation}\label{eq:kernel}
 K(r,t)=r^{2+\nu}g^{\gamma-1}b(\theta)
       =(r^2+t^2)^{\beta/2}D(2\arctan(r/t)),\qquad K(0,0)=0,
\end{equation}
the measures
$\dd\mu=r^{1-\nu}\dd r$ and $\dd\eta=t\dd t$, and the centered difference
\[
 {\cal D}_{r,e}f(v)=\frac{f(v+re)+f(v-re)-2f(v)}{2r^2}.
\]
Since $D$ is bounded from above and below, there are positive constants with
\begin{equation}\label{eq:comp}
 c_B(r^\beta+t^\beta)\le K(r,t)\le C_B(r^\beta+t^\beta).
\end{equation}
Here and below $c_B$ and $C_B$ denote generic constants that depend only on $\gamma$ and $b$; their values may change from one occurrence to the next.

\begin{proposition}[Compensated form]\label{prop:comp}
Let $f\in C_b^2(\R^3)$ and truncate both Carleman radii to $[0,R]$. Then the limit
$\delta\downarrow0$ exists and
\begin{align}
 Q_R(f,f)(v)=4\int_{\Sphere}\int_{S_e^1}\int_0^R\int_0^R
 &K(r,t)\big[({\cal D}_{r,e}f)(v)f(v+t\omega)\nonumber\\
 &{}-f(v)({\cal D}_{r,e}f)(v+t\omega)\big]
 \dd\mu\dd\eta\dd\omega\dd e .\label{eq:cancel}
\end{align}
\end{proposition}
\begin{proof}
For fixed $q=v_*-v$ the vector $x$ lies on the sphere of center $q/2$
and radius $g/2$, on which $|\nabla_x[x\cdot(q-x)]|=g$. Conversion of surface area to a
delta function yields
\[
 \dd v_*\dd\sigma=\frac4g\delta(x\cdot y)\dd x\dd y,\qquad
 \delta(x\cdot y)\dd x\dd y=r t\dd r\dd t\dd e\dd\omega .
\]
The square $[0,R]^2$ is invariant under independent sign reversals of $x$ and $y$.
For fixed $\delta>0$ we average the integrand over $e$ and $-e$ with $y$ unchanged. The
difference $f'f'_*-ff_*$ becomes
$r^2[({\cal D}_{r,e}f)(v)f(v+y)-f(v)({\cal D}_{r,e}f)(v+y)]$. The powers of $g$ and $r$ combine to
\eqref{eq:kernel} because $r/g=\sin(\theta/2)$. Since
$|{\cal D}_{r,e}f|\le\norm{\nabla^2f}_\infty/2$ and both radial measures are finite, dominated
convergence gives the assertion.
\end{proof}

Representation \eqref{eq:cancel} contains arbitrarily small deflections, and the only approximation introduced so far is the truncation
of the radii. The scattering law
enters exclusively through the kernel $K$, which is positive, homogeneous of degree $\beta$ and continuous, but in general not
smooth at the origin, and whose approximation by separated products is the object of section~\ref{sec:rank}.

\subsection{Fourier spectral discretization}\label{sec:fft}
On $[-V,V)^3$ let $f_N(v)=\sum_{k\in{\cal I}}\widehat f_k e^{i\xi_k\cdot v}$,
$\xi_k=\pi k/V$, with a rectangular set $\mathcal I$ of $N_v=N_1N_2N_3$
modes. Set $\Pi_e=I-ee^T$. The multipliers of the difference and
the circle average, respectively, are
\[
 C(r,a)=\frac{\cos(ra)-1}{r^2}=-\frac{2\sin^2(ra/2)}{r^2},\qquad
 J(t,e,k)=J_0(t|\Pi_e\xi_k|),
\]
where $J_0$ is the Bessel function of order zero. The sine formula avoids
subtraction of nearly equal constants. Inserting the series in
\eqref{eq:cancel} and using the integral representation of $J_0$ yields
\begin{align}
 \widehat Q_k&=\sum_{l+m=k}\widehat f_l\widehat f_m\,G(l,m),\label{eq:sum}\\
 G(l,m)&=8\pi\int_{\Sphere}\int_0^R\int_0^R K(r,t)
 [C(r,e\cdot\xi_l)-C(r,e\cdot\xi_m)]J(t,e,m)
 \dd\mu\dd\eta\dd e .\label{eq:mult}
\end{align}
Equation~\eqref{eq:sum} describes the exact coefficients before aliasing, whereas the computations
below use circular convolutions without padding. Both terms in
\eqref{eq:mult} are individually integrable.

\section{Low-rank approximation of the radial kernel}\label{sec:rank}
A fast evaluation of \eqref{eq:sum} requires that the radii $r$ and $t$ in the multiplier \eqref{eq:mult} be separated. This section
shows that a small number of products is sufficient for this purpose and that this number does not depend on the discretization.

\subsection{A uniform separation theorem}
A real kernel has separation rank at most $p$ if it is a sum of $p$ products
$u_j(r)v_j(t)$. We seek an approximation with relative error control up to both axes
and for arbitrarily large or small ratios $r/t$, so that no constant depends on the
smallest quadrature node.

\begin{theorem}[Uniform relative separation]\label{thm:rank}
Let $B$ belong to the class \eqref{eq:class} and let $0<\eps<1/2$. There exists a real kernel
$K_p$ of separation rank
\[
 p\le C_B(1+\log(1/\eps))^2
\]
such that $K_p$ is homogeneous of degree $\beta$, agrees with $K$ on
both axes, and satisfies
\begin{equation}\label{eq:relative}
 |K_p(r,t)-K(r,t)|\le\eps K(r,t),\qquad r,t\ge0 .
\end{equation}
In particular $K_p$ is positive off the origin. The constant depends only on $\gamma$ and $b$.
\end{theorem}

The theorem expresses that the separation rank is determined by the accuracy and the scattering law, whereas the size of the
domain in $(r,t)$ is irrelevant. This uniformity is a consequence of homogeneity, by which the separation problem becomes
one-dimensional in the variable $\log(r/t)$. The remaining obstacle is the behavior at both ends of the logarithmic axis, where
$K$ approaches pure powers of $t$ and $r$, respectively. The proof first removes these two contributions, which have rank one each, and
then expands the decaying remainder in a Fourier series.

\begin{proof}
\emph{Step 1. Separation of the axial traces.}
Put $\phi(q)=K(q,1)$, $\psi(q)=K(1,q)$, $a_0=D(0)$ and $a_\pi=D(\pi)$. By the analyticity of $D$ and
\eqref{eq:kernel} both functions have holomorphic extensions to a disk at $q=0$ with
\[
 \phi(q)=a_0+O(q),\qquad
 \psi(q)=a_\pi+O(q^2).
\]
The second estimate uses the evenness of $D$ about $\pi$. The remainder is written as $r^ht^{\beta-h}$ times a function of $\zeta=\log(r/t)$, where $h$ distributes the homogeneity between the radii such that this function decays in both directions. Choose
$\max(0,\beta-2)<h<\min(1,\beta)$, which is possible for $0<\beta<3$, and write
\begin{equation}\label{eq:split}
 K(r,t)=a_0 t^\beta+a_\pi r^\beta+r^h t^{\beta-h}F_h(\zeta).
\end{equation}
Homogeneity provides two equivalent expressions
\begin{align*}
 F_h(\zeta)&=e^{-h\zeta}(\phi(e^\zeta)-a_0)-a_\pi e^{(\beta-h)\zeta},\\
       &=e^{(\beta-h)\zeta}(\psi(e^{-\zeta})-a_\pi)-a_0e^{-h\zeta}.
\end{align*}
The first extends to a left half-plane and the second to a right half-plane.
On the remaining compact real interval local analytic extensions agree
on overlaps by uniqueness. Shrinking to a common strip gives some $\vartheta>0$
such that $F_h$ is holomorphic near $|\Im\zeta|\le\vartheta$ and
\begin{equation}\label{eq:decay}
 |F_h(\zeta)|\le C e^{-\alpha|\Re\zeta|},\quad
 \alpha=\min\{1-h,\beta-h,2-\beta+h,h\}>0.
\end{equation}
For the rest of the proof $C$ may depend on $B,h,\vartheta$.
By \eqref{eq:comp} the relative weight for real $\zeta$ satisfies
\begin{equation}\label{eq:weight}
 W(\zeta)=\frac{r^h t^{\beta-h}}{K(r,t)}
 \le \frac{C}{e^{-h\zeta}+e^{(\beta-h)\zeta}}
 \le C e^{-\min(h,\beta-h)|\zeta|}.
\end{equation}

\emph{Step 2. Periodization and frequency truncation.}
For $L\ge1$ periodize $F_h$ by
$P_L(\zeta)=\sum_{j\in\Z} F_h(\zeta+2Lj)$. The series converges normally on
the strip by \eqref{eq:decay}. On $[-L,L]$ the terms with $j\ne0$
sum in absolute value to at most $C e^{-\alpha L}$. Both $P_L$ and $F_h$
are bounded on the real line uniformly in $L$. Hence \eqref{eq:weight}
controls the error beyond the fundamental interval as well,
\[
 \sup_{\zeta\in\R} W(\zeta)|F_h(\zeta)-P_L(\zeta)|\le C e^{-\alpha L}.
\]
Write $\lambda_k=\pi k/L$. Shifting the real line to imaginary part
$-\vartheta\,\mathrm{sign}(k)$ in the Fourier integral gives
\[
 c_k=\frac1{2L}\int_\R F_h(\zeta)e^{-i\lambda_k\zeta}\dd\zeta,\qquad
 |c_k|\le\frac C L e^{-\pi\vartheta|k|/L}.
\]
The contributions of the vertical segments that close the contour vanish by \eqref{eq:decay}. Summing the geometric tail
gives $\sum_{|k|>m}|c_k|\le C e^{-\pi\vartheta m/L}$. Replacing $F_h$ in
\eqref{eq:split} by $\sum_{|k|\le m}c_ke^{i\lambda_k\zeta}$ now gives
\begin{equation}\label{eq:bound}
 \sup_{r,t>0}\frac{|K_p-K|}{K}
 \le C(e^{-\alpha L}+e^{-\pi\vartheta m/L}).
\end{equation}
Each complex term is $c_k r^{h+i\lambda_k}t^{\beta-h-i\lambda_k}$.
Combining a conjugate pair gives two real products by taking real and
imaginary parts of the two factors. Counting the constant mode and both
traces gives $p\le2m+3$. Positive real exponents make the remainder vanish
on either axis, and every term scales with degree $\beta$. Both terms in \eqref{eq:bound} are at most $\eps/(2C)$ if $L\ge\alpha^{-1}\log(2C/\eps)$ and $m\ge L\log(2C/\eps)/(\pi\vartheta)$, which holds for $L=C'(1+\log(1/\eps))$ with $C'$ sufficiently large and $m=\lceil L^2\rceil$. For $\beta\le2$ the choice $h=\min(1,\beta)/2$ maximizes $\alpha$, and without evenness of $D$ the proof remains valid for $\beta<2$ with $\max(0,\beta-1)<h<\min(1,\beta)$.
\end{proof}

\subsection{Singular-value decay of weighted radial matrices}
In computations the separated factors are not taken from the construction above but from the SVD of the kernel on the quadrature nodes, which is
optimal in the corresponding weighted norm. Theorem~\ref{thm:rank} then provides an a priori bound for the singular values.

\begin{corollary}[Weighted singular-value tail]\label{cor:svd}
Take arbitrary finite radial nodes $r_i,t_j\ge0$ and nonnegative
weights $\mu_i,\eta_j$. Let
\begin{equation}\label{eq:matrix}
 H_{ij}^{\,w}=\sqrt{\mu_i}\,K(r_i,t_j)\sqrt{\eta_j},\qquad
 \delta_p=\left(\frac{\sum_{j>p}\sigma_j^2}{\sum_{j\ge1}\sigma_j^2}\right)^{1/2},
\end{equation}
where the $\sigma_j$ are the decreasing singular values of the nonzero
matrix $H^w$. Then $\delta_p\le C_B\exp(-c_B\sqrt p)$, independently
of the nodes, weights, truncation radius and velocity grid. The same estimate
holds in relative Hilbert--Schmidt norm for the integral kernel on
$[0,R]^2$ with measures $\mu,\eta$.
\end{corollary}
\begin{proof}
Sampling \eqref{eq:relative}, multiplying by the square roots of the
weights, squaring and summing gives a rank-$p$ competitor with relative
Frobenius error at most $\eps$. Optimality of the truncated SVD \cite{EY}
shows $\delta_p\le\eps$ whenever $p\ge C_B(1+\log(1/\eps))^2$. The choice $\eps=\exp(1-\sqrt{p/C_B})$ gives the claim, with an adjusted constant
for small $p$. Integration gives the identical argument for the compact
operator from $L^2(\eta)$ to $L^2(\mu)$ by Schmidt expansion.
\end{proof}

\begin{figure}[tbp]
\centering\fig{1}{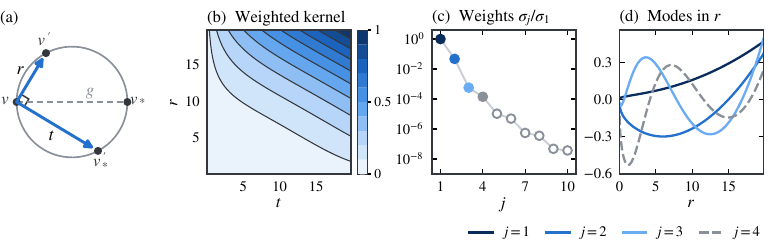}
\caption{Radial kernel for $s=4/0.62$. (a) Post-collisional velocities and Carleman radii. (b) Kernel
$r^{(1-\nu)/2}K(r,t)\,t^{1/2}$, normalized by its maximum. (c) Singular values relative to the first. (d) Leading singular functions in $r$, orthonormal in $L^2(0,R)$. Those in $t$ are similar.}\label{fig:kernel}
\end{figure}

Figure~\ref{fig:kernel} illustrates this behavior for the potential used in most computations below. The weighted kernel varies smoothly, and the second singular value amounts to
$4.7\times10^{-2}$ of the first, the third to $5.8\times10^{-4}$ and the fifth to $1.0\times10^{-5}$, so that a few terms represent the
kernel to high accuracy.

\subsection{Cutoff kernels of variable hard and soft sphere type}\label{sec:cutoff}
The variable hard sphere (VHS) model and its variable soft sphere (VSS) extension \cite{KM} have the kernels $B=g^\gamma\cos^\varrho(\theta/2)$ up to a constant, with
$\varrho=0$ for the VHS model. They are integrable, and \eqref{eq:kernel} with $\nu=0$ becomes
\begin{equation}\label{eq:vhs}
 K(r,t)=r^2t^{\varrho}(r^2+t^2)^{-a/2},\qquad a=1-\gamma+\varrho .
\end{equation}
Hard spheres have $a=0$ and rank one. For $a>0$ the trace $r^2t^{\varrho-a}$ of $K$ near the axis $r=0$ is not dominated by $K$ as $r/t\to\infty$, so that the removal of axial traces would produce
terms that dominate $K$ at the opposite axis. A uniform relative bound is therefore not available by the same argument, but the weighted estimate persists.

\begin{proposition}[Cutoff kernels]\label{prop:cutoff}
Let $K$ be given by \eqref{eq:vhs} with $\varrho\ge0$ and $0<a<2$, and let $\mu_i,\eta_j$ be the weights of the Gauss--Jacobi and Gauss--Legendre rules of
section~\ref{sec:method} with $\nu=0$. Then $\delta_p\le C_B\exp(-c_B\sqrt p)$, independently of the number of nodes and of $R$. The same
bound holds for the integral kernel on $[0,R]^2$.
\end{proposition}
\begin{proof}
Write $K=r^{2-a/2}t^{\varrho-a/2}F(\zeta)$ with $\zeta=\log(r/t)$ and $F(\zeta)=(2\cosh\zeta)^{-a/2}$. The function $F$ is holomorphic for $|\Im\zeta|<\pi/2$ and satisfies
$|F(\zeta)|\le Ce^{-a|\Re\zeta|/2}$ in every smaller strip, so that no traces have to be removed. As in Step 2 above, let $F_m$ be the truncated Fourier series of its
$2L$-periodization. On $[-L,L]$ the error is at most $C(e^{-aL/2}+e^{-\pi\vartheta m/L})$, and it is bounded on $\R$. For $|\zeta|>L$ and any $\kappa>0$ we use
$1\le e^{-\kappa L}(e^{\kappa\zeta}+e^{-\kappa\zeta})$. Hence
\[
 |K-K_p|\le C\,r^{2-a/2}t^{\varrho-a/2}\big[e^{-aL/2}+e^{-\pi\vartheta m/L}+e^{-\kappa L}\big((r/t)^{\kappa}+(t/r)^{\kappa}\big)\big],\qquad p\le2m+1 .
\]
Fix $0<\kappa<1-a/2$. Then all powers of $r$ are positive, and the squares of all powers of $t$ are integrable with respect to $t\dd t$. With $\nu=0$ both rules have the weight $q\dd q$ on $[0,R]$, and their sums of
$q^{\lambda}$, $\lambda>-2$, are bounded by $CR^{\lambda+2}$ uniformly in the number of nodes. For $\lambda>0$ this follows from monotonicity. For $\lambda\le0$ it follows as in the proof of
Theorem~\ref{thm:mult}, since the even derivatives of $q^\lambda$ are positive and all nodes lie in $(0,R)$. The weighted norm of the error is thus at most
$CR^{4+\varrho-a}(e^{-aL/2}+e^{-\pi\vartheta m/L}+e^{-\kappa L})$. Since $K\ge c\,r^2t^{\varrho}R^{-a}$, the weighted norm of $K$ is at least
$cR^{4+\varrho-a}$ for $n_r\ge2$. This follows from Jensen's inequality and the exact first moments of both rules, applied to $r^4$ and to $t^{2\varrho}$ if $2\varrho\ge1$, and to $t^2$ after the bound $t^{2\varrho}\ge R^{2\varrho-2}t^2$ on $[0,R]$ if $2\varrho<1$. The choice $m=\lceil L^2\rceil$ and the optimality of the SVD complete the proof.
\end{proof}

\subsection{Preservation of positivity and entropy dissipation}
Besides the size of the error it is of interest whether the approximation respects the structure of the collision operator. For positive $f$ and a kernel $B$ let
\[
 {\cal P}_B(f)=\tfrac14\int B\,(f'f_*'-ff_*)
 \log\!\left(\frac{f'f_*'}{ff_*}\right)\dd\sigma\dd v_*\dd v
\]
denote the entropy dissipation.

\begin{proposition}\label{prop:entropy}
Let $K_p$ be the kernel of Theorem~\ref{thm:rank} and $B_p=(K_p/K)B$. Then $B_p$ is a nonnegative
collision kernel with the same microreversibility as $B$, and
\[
 (1-\eps){\cal P}_B(f)\le{\cal P}_{B_p}(f)\le(1+\eps){\cal P}_B(f)
\]
for every positive $f$ with finite entropy dissipation.
\end{proposition}
\begin{proof}
Both kernels are homogeneous of degree $\beta$, so $K_p/K$ is a function of $r/t$ and
hence of $\theta$ alone. By \eqref{eq:relative} its values lie in $[1-\eps,1+\eps]$. The angle $\theta$ is invariant
under the maps $(v,v_*,\sigma)\mapsto(v_*,v,-\sigma)$ and $(v,v_*,\sigma)\mapsto(v',v_*',(v-v_*)/g)$, and the
integrand of ${\cal P}_B$ is nonnegative.
\end{proof}

The approximate kernel of Theorem~\ref{thm:rank} is thus itself an admissible non-cutoff scattering law. This property relies on the pointwise
bound \eqref{eq:relative}. It does not extend automatically to the truncated SVD, which controls a weighted mean-square error, and no
discrete entropy stability of the spectral scheme is claimed.
\section{Low-rank fast spectral method}\label{sec:method}
The method consists of a precomputation, in which the scattering law is factorized, and of an evaluation step that involves only FFTs and
pointwise products.

\subsection{Radial quadrature and singular value decomposition}
The measure $\mu$ is discretized by Gauss--Jacobi quadrature with nodes $r_i$ and weights
$\mu_i$, and $\eta$ by Gauss--Legendre quadrature with nodes $t_b$ and the factor $t$ included in the
weights $\eta_b$. Both rules have $n_r$ nodes, and the scattering law is evaluated from
\eqref{eq:def} and \eqref{eq:angular} at the $n_r^2$ angles $2\arctan(r_i/t_b)$. Using each row of the weighted matrix $H^w$ in
\eqref{eq:matrix} as one separated term gives the \emph{direct radial quadrature}, the reference below. The low-rank method replaces $H^w$ by its truncated SVD
$H_p^w=U_p\Sigma_pV_p^T$, whose rank is selected from the error $\delta_p$ bounded in Corollary~\ref{cor:svd}.

\subsection{Separated filters and evaluation algorithm}
Use $M$ directions $e_d$ with positive weights $w_d$ that sum to $4\pi$. Each $e_d$ represents the pair $\pm e_d$, which is possible because the integrand is even in $e$. For each direction and each $j\le p$ define the filters
\begin{align*}
 A_{dj}(k)&=\sqrt{\sigma_j}\sum_i\sqrt{\mu_i}\,(U_p)_{ij}
              C(r_i,e_d\cdot\xi_k),\\
 B_{dj}(k)&=\sqrt{\sigma_j}\sum_b\sqrt{\eta_b}\,(V_p)_{bj}
              J(t_b,e_d,k),
\end{align*}
and $S(k)=\sum_{d,j}w_dA_{dj}(k)B_{dj}(k)$. With
$\mathcal T(A)=\mathcal F^{-1}(A\widehat f)$ the collocation form of \eqref{eq:sum} is
\begin{equation}\label{eq:implementation}
 Q_{R,p}=8\pi\left[\sum_{d=1}^M w_d\sum_{j=1}^p
 \mathcal T(A_{dj})\,\mathcal T(B_{dj})-f_N\,\mathcal T(S)\right].
\end{equation}
Both terms of the multiplier \eqref{eq:mult} are recovered in this way, since the first product contributes $A_{dj}(l)B_{dj}(m)$ and the second
$A_{dj}(m)B_{dj}(m)$. The last term in \eqref{eq:implementation}
takes the place of the collision frequency, which is infinite for the non-cutoff operator without compensation.
The complete procedure is summarized in Table~\ref{tab:alg}.

\begin{table}[t]
\caption{Low-rank fast spectral method. Steps 1--3 are performed once for a given
scattering law and velocity grid.}\label{tab:alg}
\centering\small
\begin{tabular}{@{}rp{.89\linewidth}@{}}
\toprule
\multicolumn{2}{@{}l}{\emph{Precomputation}}\\
1 & Evaluate $K(r_i,t_b)$ from \eqref{eq:def}, \eqref{eq:angular} and \eqref{eq:kernel}, and form $H^w$.\\
2 & Compute the SVD of $H^w$ and choose $p$ such that $\delta_p$ meets the prescribed tolerance.\\
3 & Assemble $A_{dj}$, $B_{dj}$ for $d\le M$, $j\le p$, and $S$.\\\midrule
\multicolumn{2}{@{}l}{\emph{Evaluation for a given distribution}}\\
4 & Compute $\widehat f$ by one FFT.\\
5 & For all $d,j$ compute $\mathcal T(A_{dj})$ and $\mathcal T(B_{dj})$ and accumulate
their weighted product.\\
6 & Compute $\mathcal T(S)$, multiply by $f_N$ and subtract according to \eqref{eq:implementation}.\\
\bottomrule
\end{tabular}
\end{table}

The direct radial quadrature corresponds to the quadrature of
\cite{WLZR} applied to the radial kernel. Since it shares nodes, directions and transforms with the low-rank method, the difference between the two methods in the experiments below is due to
the radial compression alone.

\subsection{Computational complexity}\label{sec:cost}
For a velocity grid with $N_v$ points, one evaluation requires
\begin{equation}\label{eq:cost}
 O(MpN_v\log N_v)\quad\text{instead of}\quad O(Mn_rN_v\log N_v)
\end{equation}
operations. For $N_v=N^3$ and $n_r\asymp N$ this replaces a factor of order $N$ by
a rank that is bounded independently of $N$. The filters occupy $O(MpN_v)$ memory. The SVD
costs $O(n_r^3)$ and the assembly $O(Mpn_rN_v)$ operations. Both are independent of the distribution and
of the number of physical cells.

A further reduction by a constant factor is possible because the filters are real and even and $\widehat f$ is Hermitian, so that
$\mathcal T(A_{dj})$ and $\mathcal T(B_{dj})$ are real. One complex transform then yields both factors of a term as its real and imaginary parts,
\begin{equation}\label{eq:pack}
 \mathcal F^{-1}\big[(A_{dj}+iB_{dj})\widehat f\,\big]
 =\mathcal T(A_{dj})+i\,\mathcal T(B_{dj}),
\end{equation}
and the leading count decreases from $2Mp$ to $Mp$ transforms. On even grids the filters are
symmetrized on the Nyquist planes, and the two factors are scaled to comparable magnitude in order to
limit the propagation of rounding errors.

\subsection{Product integration for general central potentials}\label{sec:pi}
The algorithm uses the scattering law only through the matrix $H^w$ and is therefore not restricted to the kernels covered by the theory. For a central
potential with classical differential cross-section $\sigma(g,\theta)$ the kernel becomes
$K(r,t)=r^{2+\nu}\sigma(g,\theta)$. A potential with an attractive well has a rainbow angle, at which
$\dd\theta/\dd\ell=0$ for the impact parameter $\ell$ and $\sigma$ is unbounded. Since this
angle depends on the energy, the singularity lies on a curve in the $(r,t)$ plane, and sampling of
$K$ at quadrature nodes converges slowly. We therefore integrate the kernel against the
Lagrange polynomials $\phi_i$ and $\psi_b$ of the radial nodes. The samples
$\mu_iK(r_i,t_b)\eta_b$ are replaced by
\begin{equation}\label{eq:pi}
 W_{ib}=\int_0^\infty\frac{g^5}{4}\int_0^\infty
   \sin^2\frac{\theta}{2}\;\phi_i\!\Big(g\sin\frac\theta2\Big)
   \psi_b\!\Big(g\cos\frac\theta2\Big)\,\ell\dd\ell\dd g ,
\end{equation}
where $\theta=\theta(\ell,g)$ is the deflection angle folded to $[0,\pi]$ and the integrand
vanishes outside $[0,R]^2$. The identity $\sigma\sin\theta\dd\theta=\ell\dd\ell$ eliminates the cross-section
together with its singularities and accounts for all branches of the deflection function. The matrix
$W_{ib}/\sqrt{\mu_i\eta_b}$ takes the place of $H^w$, and the evaluation algorithm is unchanged.
\section{Error analysis}\label{sec:error}
It remains to quantify how an error of the radial kernel affects the collision operator.
Since the multiplier $G$ in \eqref{eq:mult} is linear in $K$, and the direction and radial measures are identical for the
exact and the approximate kernel, the effect of the low-rank
approximation can be isolated from all other discretization errors. Of the two estimates below, the first applies to the kernel of Theorem~\ref{thm:rank} and the second to the truncated SVD.

\subsection{Estimates for the collision multiplier}
\begin{theorem}[Multiplier error]\label{thm:mult}
Let $\widetilde K=K+E$ and $\Delta G=G_{\widetilde K}-G_K$.
If $|E|\le\eps K$ on $[0,R]^2$, then
\begin{equation}\label{eq:relG}
 |\Delta G(l,m)|\le C_B\eps R^{\beta+2}
 (|\xi_l|^\nu+|\xi_m|^\nu).
\end{equation}
If $\norm E_{L^2(\mu\otimes\eta)}\le\delta\norm K_{L^2(\mu\otimes\eta)}$, then
\begin{equation}\label{eq:svdG}
 |\Delta G(l,m)|\le C_B\delta R^{\beta+3-\nu/2}
 (|\xi_l|^{1+\nu/2}+|\xi_m|^{1+\nu/2}).
\end{equation}
Both bounds also hold, with constants independent of $n_r$ and $M$, for the quadrature rules
of section~\ref{sec:method}. Estimate \eqref{eq:svdG} also holds for the cutoff kernels \eqref{eq:vhs} with $\nu=0$ and $\beta=\gamma+1$, where $\beta>\varrho\ge0$ because $a<2$. In \eqref{eq:svdG} the discrete relative norm for the truncated SVD
is $\delta_p$.
\end{theorem}
\begin{proof}
For $j=1,2$ and $a\ne0$,
\begin{equation}\label{eq:Cbound}
 \int_0^R |C(r,a)|^j\dd\mu
 \le 8^j\int_0^\infty \frac{r^{1-\nu}\dd r}{(r+|a|^{-1})^{2j}}
 \le C_B |a|^{2j-2+\nu}.
\end{equation}
The first inequality follows from $|C|\le\min(a^2/2,2/r^2)$ and the
second by scaling. For $\nu=0$ it remains valid for $j=2$. At $a=0$ the left side vanishes. Since $|J_0|\le1$
and $\sup K\le C_B R^\beta$, the case $j=1$ proves \eqref{eq:relG}.
For \eqref{eq:svdG}, apply Cauchy--Schwarz, use
$\norm K_2\le C_B R^{\beta+2-\nu/2}$ and
$\norm{C(\cdot,a)J}_2\le C_B R |a|^{1+\nu/2}$ by $j=2$.

For a Gaussian rule with $n_r$ nodes, the Hermite polynomial of degree at
most $2n_r-1$ matching values and first derivatives there minorizes
$(r+|a|^{-1})^{-2j}$ on $[0,R]$. This follows from its nonnegative
$2n_r$th derivative and the squared nodal product in the remainder.
Exact integration of this interpolant bounds the Gaussian sum by the
integral of the function itself. Both radial rules integrate their total masses
exactly. The discrete proof follows with the same constants.
\end{proof}

\begin{remark}[Sharpness]
The frequency power in \eqref{eq:relG} cannot be improved for the class of relative
perturbations. Take $E=\eps K$ and $m=0$. Then $J=1$ and the integrand of $\Delta G$ has a fixed sign. On the set
$|e\cdot\xi_l|\ge|\xi_l|/2$, $t\in[R/2,R]$, $r|e\cdot\xi_l|\in[1,2]$ the lower bound in \eqref{eq:comp} gives
$|\Delta G(l,0)|\ge c_B\eps R^{\beta+2}|\xi_l|^\nu$ for $R|\xi_l|\ge4$.
\end{remark}

\subsection{Error of the low-rank collision operator}
The second estimate of Theorem~\ref{thm:mult} applies to the truncated SVD and can be combined with the decay of the singular
values. Define $\mathcal A_q(f_N)=\sum_k |\xi_k|^q|\widehat f_k|$ with unit
weight for $q=0$. Let $Q_{R,n_r}$ denote the operator with direct radial quadrature and $Q_{R,p}$ the
operator with the truncated SVD on the same nodes.

\begin{corollary}[Collision error in terms of the rank]\label{cor:Q}
Let $B$ belong to the class \eqref{eq:class} or be a cutoff kernel \eqref{eq:vhs} with $\varrho\ge0$, $0<a<2$ and $\nu=0$.
There are constants $C_B,c_B>0$ independent of $n_r$, $M$, $R$ and the velocity grid such that
\begin{equation}\label{eq:Qerr}
 \norm{Q_{R,p}(f_N,f_N)-Q_{R,n_r}(f_N,f_N)}_\infty
 \le C_Be^{-c_B\sqrt p}\,R^{\beta+3-\nu/2}
 \mathcal A_0(f_N)\,\mathcal A_{1+\nu/2}(f_N).
\end{equation}
\end{corollary}
\begin{proof}
Insert \eqref{eq:svdG} with $\delta=\delta_p$ into \eqref{eq:sum}, sum over $l$ and $m$, and apply
Corollary~\ref{cor:svd} or Proposition~\ref{prop:cutoff}. The same argument applies to aliased products at the grid points.
\end{proof}

If the Fourier sums $\mathcal A_0$ and $\mathcal A_{1+\nu/2}$ are bounded uniformly in the velocity resolution, the rank required for a
given absolute accuracy at fixed $R$ is independent of the grid. The estimate is absolute. Since the collision
operator vanishes at equilibrium, no bound on the relative error can hold uniformly in $f$, and
relative errors are examined numerically in the following sections.
\section{Numerical experiments for the collision operator}\label{sec:hom}
The first series of experiments concerns the rank, the error and the cost of the collision operator for prescribed distributions.

\subsection{Discretization parameters and error measures}
The directions are the tensor product of a Gauss--Legendre rule in the polar cosine and a
uniform azimuthal rule. Unless stated otherwise $s=4/0.62$, for which $\nu=0.31$,
$\gamma=0.38$, $\beta=1.69$ and the viscosity is proportional to $T^{0.81}$. The quantity
\[
 {\cal E}_Q=\norm{Q-Q_{\rm ref}}_2/\norm{Q_{\rm ref}}_2
\]
is the relative discrete $L^2$ error in velocity, extended to all physical cells where applicable. The reference
$Q_{\rm ref}$ always uses the same scattering law. All compared methods are our own implementations and share the transforms and direction
rules. In this section the two factors of a term are transformed separately.

\subsection{Numerical rank for different scattering laws}\label{sec:laws}
Corollary~\ref{cor:svd} bounds the singular-value tail independently of the radial quadrature, and the computations confirm this: for $s=4/0.62$ the tails
for $n_r=24$ and $n_r=96$ coincide down to about $10^{-9}$. The analytic expansion of Theorem~\ref{thm:rank} converges as well, but since it
requires far more terms than the SVD, the latter is used below (see the supplementary material).

Table~\ref{tab:laws} examines how the rank depends on the interaction. It contains IPL potentials from soft to nearly rigid molecules, two non-cutoff model
kernels with independent exponents, and the cutoff laws $\sigma\propto g^{1-2\omega}\cos^{2(\alpha-1)}(\theta/2)$ of VHS ($\alpha=1$) and VSS type, for which $\gamma=2-2\omega$ and $\varrho=2\alpha-2$, all of which are covered by Corollary~\ref{cor:svd} or Proposition~\ref{prop:cutoff}.
Throughout, a tolerance of $10^{-4}$ requires rank three to five and $10^{-6}$ rank five to nine, identically for $n_r=32$ and $64$.

\begin{table}[htbp]
\caption{Smallest rank with $\delta_p$ below a prescribed tolerance, and $\delta_4$, for $R=19.8$ and $n_r=64$.}\label{tab:laws}
\centering\small
\begin{tabular*}{.86\linewidth}{@{\extracolsep{\fill}}lrrrr@{}}
\toprule
Scattering law & $10^{-3}$ & $10^{-4}$ & $10^{-6}$ & $\delta_4$\\\midrule
IPL, $s=2.2$ & 3 & 4 & 8 & $\e{9.9}{-5}$\\
IPL, $s=4$ & 3 & 4 & 7 & $\e{2.4}{-5}$\\
IPL, $s=4/0.62$ & 2 & 4 & 6 & $\e{1.2}{-5}$\\
IPL, $s=12$ & 2 & 3 & 6 & $\e{7.5}{-6}$\\
IPL, $s=50$ & 2 & 3 & 5 & $\e{3.0}{-6}$\\
$b\propto\sin^{-2-\nu}(\theta/2)$, $\gamma=0$, $\nu=0.5$ & 3 & 4 & 7 & $\e{3.1}{-5}$\\
$b\propto\sin^{-2-\nu}(\theta/2)$, $\gamma=1$, $\nu=0.5$ & 3 & 3 & 6 & $\e{9.4}{-6}$\\
VHS, $\omega=0.81$ & 3 & 4 & 8 & $\e{6.5}{-5}$\\
VHS, $\omega=1$ & 3 & 5 & 9 & $\e{2.0}{-4}$\\
VSS, $\omega=0.74$, $\alpha=1.36$ & 3 & 5 & 9 & $\e{1.4}{-4}$\\
\bottomrule
\end{tabular*}
\end{table}

\subsection{Accuracy for spatially homogeneous distributions}
We next consider the error of the collision field for prescribed distributions. The computations use $48^3$ velocities with $V=12$, $R=8$, $n_r=24$ and $M=64$, and denote by $G(u,\Sigma)$ the normalized Gaussian with mean $u$ and
covariance $\Sigma$. The tests comprise the mixture
$f_{\rm mix}=0.7G(0.7a,0.7I)+0.3G(-(0.49/0.3)a,1.1I)$ with $a$ parallel to $(1,0.6,0.3)$, the anisotropic Gaussian
$f_{\rm aniso}=G(0,\operatorname{diag}(1.5,0.8,0.7))$, and for Maxwell molecules the
Bobylev--Krook--Wu (BKW) solution \cite{KW}
\[
 f_{\rm BKW}=G(0,b_*I)
 \Big(\frac{5b_*-3}{2b_*}+\frac{1-b_*}{2b_*^2}|v|^2\Big),
 \quad Q_{\rm exact}=\frac{1-b_*}{6}\partial_{b_*}f_{\rm BKW},\quad b_*=0.8 .
\]
For the BKW solution the direct quadrature reproduces $Q_{\rm exact}$ with a relative error of $4.0\times10^{-5}$, which measures the
discretization error. The additional error of the low-rank approximation with respect to the direct quadrature, listed in the supplementary material, is at most $8.9\times10^{-5}$ for rank four, comparable to this level, and $1.5\times10^{-7}$ for rank six, which is negligible.

\subsection{Dependence of the rank on the velocity domain and grid}\label{sec:vscan}
The practical benefit of the method depends on the number of terms that a direct quadrature needs for the same accuracy. This number is expected to grow
in problems with large velocity domains, such as strong shocks. We therefore consider the 64 bimodal states
\begin{equation}\label{eq:bimodal}
 f=a_i{\cal M}_1+(1-a_i){\cal M}_2,\qquad i=1,\dots,64,
\end{equation}
where ${\cal M}_1$ and ${\cal M}_2$ are the upstream and downstream Maxwellians of shocks at Mach 10, 15 and 20, and $a_i$ varies between $0.98$ and $0.02$. The parameters are $M=80$ and
$R=0.75V$. The reference uses $n_r=128$, and the SVD is computed on 64 nodes.

\begin{table}[htbp]
\caption{Smallest number of radial nodes $n_r$ of the direct quadrature and smallest rank $p$, among the tested values, with
${\cal E}_Q<10^{-6}$ for the bimodal states \eqref{eq:bimodal}. The last column is the ratio $n_r/p$ of the numbers of transforms.}\label{tab:vscan}
\centering\small
\begin{tabular*}{.98\linewidth}{@{\extracolsep{\fill}}rrlrrrrr@{}}
\toprule
Ma & $V$ & Velocity grid & $n_r$ & ${\cal E}_Q$ & $p$ & ${\cal E}_Q$ & Time ratio\\\midrule
10 & 26.4 & $64\times48^2$ & 32 & $\e{1.0}{-9}$ & 8 & $\e{1.5}{-8}$ & 4.0\\
10 & 26.4 & $80\times64^2$ & 32 & $\e{3.5}{-7}$ & 6 & $\e{4.3}{-7}$ & 5.3\\
10 & 26.4 & $96\times72^2$ & 48 & $\e{9.4}{-14}$ & 6 & $\e{2.1}{-7}$ & 8.0\\
10 & 26.4 & $128\times96^2$ & 48 & $\e{6.1}{-12}$ & 6 & $\e{1.5}{-7}$ & 8.0\\
10 & 39.6 & $96\times72^2$ & 48 & $\e{5.3}{-11}$ & 8 & $\e{4.1}{-7}$ & 6.0\\
15 & 39.7 & $96\times72^2$ & 48 & $\e{1.7}{-10}$ & 8 & $\e{2.9}{-7}$ & 6.0\\
10 & 52.8 & $128\times96^2$ & 64 & $\e{3.5}{-12}$ & 10 & $\e{1.1}{-8}$ & 6.4\\
20 & 52.8 & $128\times96^2$ & 64 & $\e{3.7}{-12}$ & 8 & $\e{8.0}{-7}$ & 8.0\\
\bottomrule
\end{tabular*}
\end{table}

Table~\ref{tab:vscan} and Figure~SM7.1 of the supplementary material show a clear difference between the two methods. As the domain is enlarged and the grid
is refined, the number of nodes of the direct quadrature increases from 32 to 64, whereas the rank remains between six and ten, and
the number of transforms is consequently reduced by factors of four to eight. The moderate variation of
the rank does not contradict Corollary~\ref{cor:svd}, which controls the weighted norm on $[0,R]^2$: in a larger domain the cold upstream state
occupies a smaller part of this square, so that the same weighted error has a larger effect on it. The SVD must, however, be computed on a quadrature that resolves the Fourier
factors, since at $V=52.8$ a decomposition on 32 nodes inherits their quadrature error of $3.3\times10^{-3}$.

\subsection{Comparison with existing separated representations}\label{sec:compare}
The proposed method is compared with the two classes of methods discussed in the introduction. The first is represented by the separable model kernel $g^{\alpha}\sin^{\alpha-1}(\theta/2)$ of \cite{MP,Wu}
with $\alpha=0.38$, the second by the relative-speed quadrature of \cite{Gamba} with the cancellation of
\cite{HQ}, applied to the IPL kernel. All computations use a $32^3$ grid with $V=8$ and $R=6$. Errors are maxima over four
nonequilibrium distributions and are measured against a refined solution with the same scattering law.

\begin{table}[htbp]
\caption{Separated terms and collision error on $32^3$ velocities. Terms are
directions times radial terms. The stress error refers to the production of
the deviatoric stress.}\label{tab:compare}
\centering\small
\begin{tabular*}{\linewidth}{@{\extracolsep{\fill}}llrrrr@{}}
\toprule
Scattering law & Radial separation & Terms & FFTs & ${\cal E}_Q$ & Stress error\\\midrule
Model & exact & $64\times1$ & 130 & $\e{1.2}{-3}$ & $\e{3.6}{-6}$\\
Model & exact & $144\times1$ & 290 & $\e{5.8}{-6}$ & $\e{1.9}{-7}$\\\midrule
IPL & low rank & $64\times1$ & 130 & $\e{4.3}{-1}$ & $\e{2.5}{-1}$\\
IPL & low rank & $64\times2$ & 258 & $\e{2.0}{-3}$ & $\e{6.2}{-4}$\\
IPL & low rank & $64\times4$ & 514 & $\e{1.8}{-3}$ & $\e{3.2}{-6}$\\
IPL & low rank & $144\times4$ & 1154 & $\e{1.0}{-5}$ & $\e{2.1}{-7}$\\
IPL & quadrature, $n_r=32$ & $64\times32$ & 4098 & $\e{1.8}{-3}$ & $\e{3.2}{-6}$\\\midrule
IPL & relative speed & $64\times8$ & 1537 & $\e{1.5}{-2}$ & $\e{1.1}{-4}$\\
IPL & relative speed & $144\times8$ & 3457 & $\e{9.2}{-4}$ & $\e{4.2}{-5}$\\
\bottomrule
\end{tabular*}
\end{table}

Table~\ref{tab:compare} shows that rank two suffices for an error of $2\times10^{-3}$ and rank four for an error of $10^{-5}$ if the number of
directions is chosen accordingly, and that beyond rank four the error is determined by the direction rule. The relative-speed quadrature requires 512 terms for an error of $1.5\times10^{-2}$ and 1152 terms for $9.2\times10^{-4}$, whereas the proposed method reaches $2.0\times10^{-3}$ with 128 and $1.0\times10^{-5}$ with 576 terms. The separable model kernel is the least expensive, as it requires a single radial term, but it modifies the scattering law: after
matching of the stress relaxation its collision field differs from that of the IPL kernel by $2.7\%$ to $7.1\%$, and for the isotropic VHS kernel with
equal second transport rate the production of a fourth-order moment of $f_{\rm mix}$ deviates by $14\%$. The proposed method
avoids this modeling error at the cost of two to four terms per direction.

\subsection{Lennard-Jones potential}\label{sec:lj}
As an example of a potential with an attractive well we consider the Lennard-Jones potential with well depth
$\epsilon$, whose attractive tail corresponds to $\nu=1/3$. The kernel is computed by the product integration of section~\ref{sec:pi}, and the setting is that of section~\ref{sec:compare} with $M=144$. The reduced
temperature is $T^*=k_BT/\epsilon$. The product integration is accurate: for the IPL potential it agrees with the sampled kernel to $7\times10^{-9}$, and for the Lennard-Jones potential the results with 16 and 96
nodes agree to $3\times10^{-7}$ at $T^*=5$ and $6\times10^{-7}$ at $T^*=2$, whereas sampling of the cross-section with 32 and 48 nodes gives results that
differ by $2.4\times10^{-3}$ at $T^*=5$. On 16 nodes, rank four yields errors of $1.4\times10^{-4}$ and
$3.2\times10^{-4}$, and rank eight $2.8\times10^{-6}$ and $1.3\times10^{-6}$. The rank increases for colder gases, in which the attractive well has a stronger influence: at $T^*=1.25$ and $0.5$ rank twelve on 24 nodes gives
$4\times10^{-6}$ and $1.3\times10^{-5}$. As an independent verification, the reduced viscosity integral $\Omega^{(2,2)*}$ computed from the stress relaxation of the
collision operator equals $1.5932$ and $1.0934$ at $T^*=1$ and $2.5$, compared with $1.5916$ and $1.0936$ from direct
quadrature of the deflection function. The method is thus applicable to potentials with an energy scale, for which neither Theorem~\ref{thm:rank} nor Proposition~\ref{prop:cutoff} applies.
\section{Applications to spatially inhomogeneous flows}\label{sec:flows}
In flow computations the error of the collision operator interacts with transport, boundary
conditions and the iterative solution, and it can accumulate during the iteration. The second series of experiments examines whether the accuracy persists in complete computations.

\subsection{Numerical scheme and test configurations}\label{sec:scheme}
Let $Q_h$ be the discrete collision operator, $M_f$ the local moment-matched Maxwellian,
$\chi=(1,v_1,v_2,v_3,|v|^2/2)^T$ and $\langle\cdot\rangle$ the velocity quadrature. Conservation is enforced by
\begin{equation}\label{eq:projection}
 Q_c(f)=b_f-M_f\chi^T\langle M_f\chi\chi^T\rangle^{-1}\langle\chi b_f\rangle,\qquad
 b_f=Q_h(f,f)-Q_h(M_f,M_f),
\end{equation}
which satisfies $\langle\chi Q_c\rangle=0$ and vanishes at the discrete equilibrium. With $\mathcal L$ the first-order upwind
discretization of $v\cdot\nabla_X$, the distribution is advanced by
\begin{equation}\label{eq:iter}
 [(\Delta\tau)^{-1}+c/\tau_\mu+{\cal L}]\,\Delta f
    =Q_c(f)-{\cal L}f,\qquad f\gets f+\Delta f ,
\end{equation}
where $\tau_\mu$ is the viscous relaxation time. The linear system is solved approximately by lower--upper symmetric
Gauss--Seidel sweeps. Unless stated otherwise the computations use $c=10$ and a large step $\Delta\tau$, and stop when the relative conservative
residual $R_U$ and the kinetic residual are below $10^{-6}$.

The three configurations in Table~\ref{tab:setup} cover different types of nonequilibrium. The normal shock connects the supersonic and the
subsonic Rankine--Hugoniot state and exhibits strongly non-Maxwellian distributions. The flow in the cavity, which has diffuse walls at temperature $T_w=0.5$ and a moving lid, remains close to
equilibrium. The flow past a cylinder of unit radius with a
diffuse wall at the free-stream temperature combines both regimes. It is computed on a body-fitted grid with a first cell of thickness $0.04$.
The direct radial quadrature with $n_r=32$ and $R=0.75V$ serves as reference, and the SVD uses the same nodes. All methods are
evaluated with \eqref{eq:pack}.

\begin{table}[htbp]
\caption{Configurations of the flow computations.}\label{tab:setup}
\centering\footnotesize\setlength{\tabcolsep}{3pt}
\begin{tabular*}{\linewidth}{@{\extracolsep{\fill}}lllll@{}}
\toprule
Problem & Parameters & Spatial grid & Velocity grid, $V$ & $M$\\\midrule
Normal shock & $\mathrm{Ma}=10$, $\mathrm{Kn}=1$ & 128 cells on $[-40,24]$ & $96\times72\times72$, 26.4 & 192\\
Cavity & $\mathrm{Kn}=0.1$, $U_{\rm lid}=0.183$ & $64\times64$ & $32\times32\times32$, 5.4 & 80\\
Cylinder & $\mathrm{Ma}=5$, $\mathrm{Kn}=1$ & $48\times48$ & $48\times48\times40$, 12 & 80\\
\bottomrule
\end{tabular*}
\end{table}

\subsection{Normal shock wave at Mach 10}\label{sec:shock}
The computation starts from the two Maxwellian end states joined at $x=-8$ and advances in pseudo time with $c=3$ and a
Courant number of $4$ for a fixed number of 440 steps. The residual then is $R_U=7.0\times10^{-5}$, and the shock center has settled at $x=-8.40$.

\begin{figure}[htbp]
\centering\fig{1}{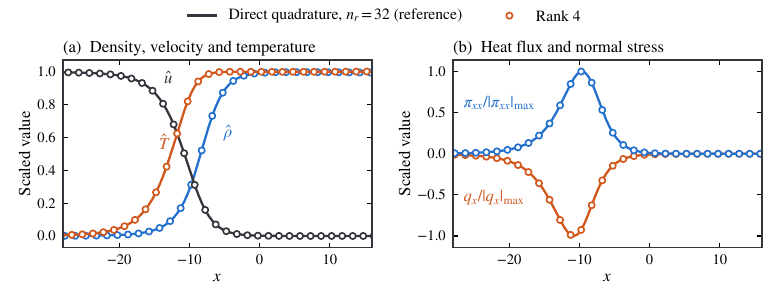}
\caption{Mach 10 shock after 440 steps. (a) Density, velocity and temperature, scaled between the end states.
(b) Heat flux and normal stress, divided by their maxima.}\label{fig:shock}
\end{figure}
\begin{figure}[htbp]
\centering\fig{1}{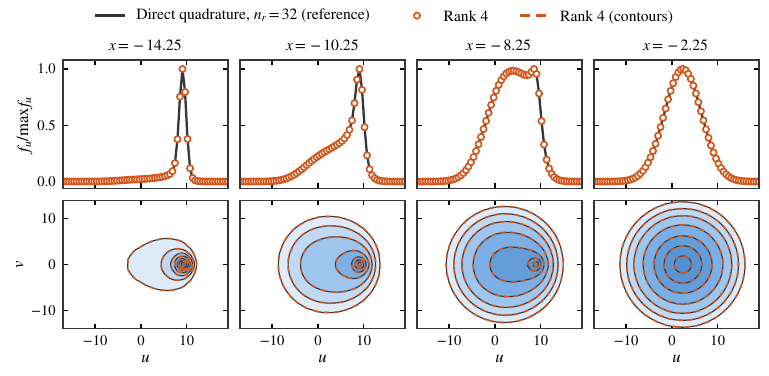}
\caption{Velocity distributions at four positions in the Mach 10 shock. Top, $f_u=\int f\dd v\dd w$. Bottom, $\int f\dd w$, with contours at
$0.003$, $0.01$, $0.03$, $0.1$, $0.3$, $0.6$ and $0.9$. All quantities are divided by their maxima.}\label{fig:shockf}
\end{figure}

In Figure~\ref{fig:shock} the macroscopic profiles for rank four cannot be distinguished from those of the direct quadrature, so that the distributions in Figure~\ref{fig:shockf}
provide the more sensitive test. Inside the shock they consist of a narrow peak of upstream molecules and a broad population of
scattered molecules, and the low-rank solution reproduces the transition between the two populations at all positions: the relative $L^2$ difference of $f_u$ is
at most $1.5\times10^{-5}$ inside the shock and decreases to $2.6\times10^{-8}$
downstream. In the heat flux the error is $6.2\times10^{-7}$ for rank four and $1.3\times10^{-8}$ for rank six. Since both values are the same after 240 and after 440 steps, the compression error does not accumulate during the iteration, and it is negligible in comparison with the change of $1.4\times10^{-2}$ caused by the coarser velocity grid $64\times48\times48$.

\subsection{Lid-driven cavity flow}\label{sec:cavity}
\begin{figure}[htbp]
\centering\fig{1}{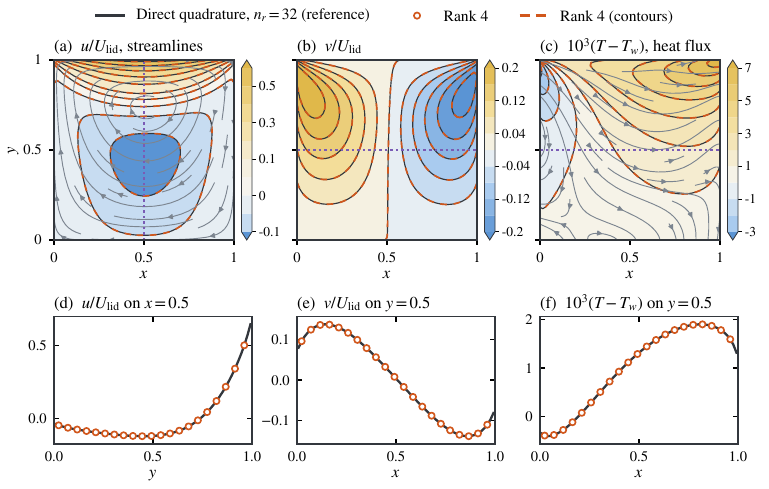}
\caption{Lid-driven cavity flow at $\mathrm{Kn}=0.1$. Top, velocity components and temperature. The isolines bound the color
bands. Gray lines are streamlines in (a) and heat-flux lines in (c). Bottom, profiles along the dotted lines.}\label{fig:cavity}
\end{figure}

The cavity flow tests the opposite regime of small deviations from equilibrium. The temperature deviates from $T_w$ by less than two percent, and the
heat flux is partly directed from the cold to the hot region, a rarefaction effect that is not described by
Fourier's law. Figure~\ref{fig:cavity} shows that the rank-four solution agrees with the reference in the velocity components and in the temperature. Moreover, the
iteration converges in 979 steps for all three methods, so that the low-rank approximation affects neither the solution nor the convergence of the
solver. The heat-flux errors of $6.0\times10^{-7}$ for rank four and $2.4\times10^{-9}$ for rank six are far below the change of $2.6\times10^{-5}$ that results when the number of directions is increased from
80 to 192.

\subsection{Supersonic flow past a circular cylinder}\label{sec:cylinder}
\begin{figure}[htbp]
\centering\fig{1}{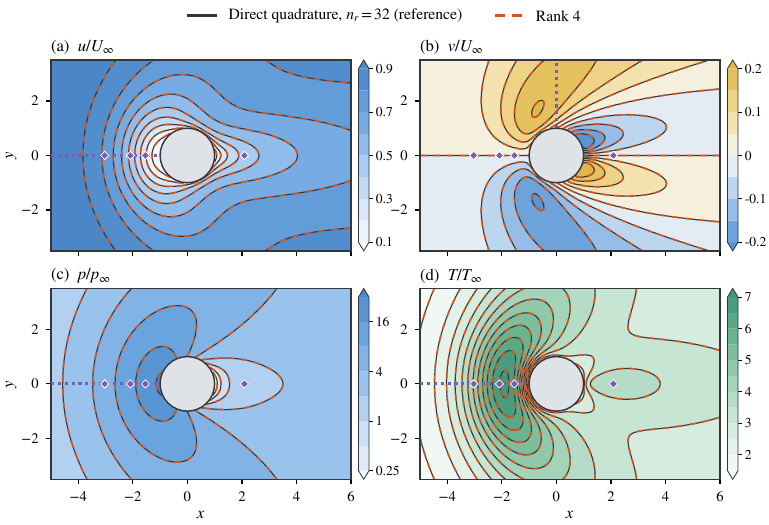}
\caption{Flow past a cylinder at $\mathrm{Ma}=5$ and $\mathrm{Kn}=1$, detail of the computational domain. Dotted
lines mark the profiles of Figure~\ref{fig:cylline}(a)--(d), diamonds the positions of Figure~\ref{fig:cylf}.}\label{fig:cylinder}
\end{figure}
\begin{figure}[htbp]
\centering\fig{1}{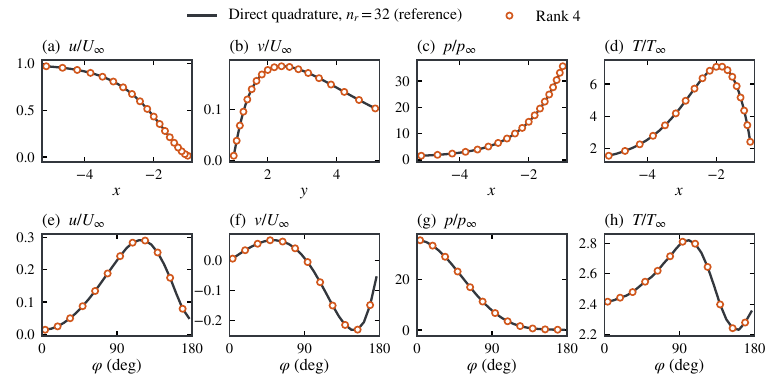}
\caption{Profiles for the flow past a cylinder. (a), (c), (d) Stagnation line. (b) Line $x=0$ above the
cylinder. (e)--(h) First layer of cells, $r=1.02$, as a function of the angle $\varphi$ from the stagnation point.}\label{fig:cylline}
\end{figure}
\begin{figure}[htbp]
\centering\fig{1}{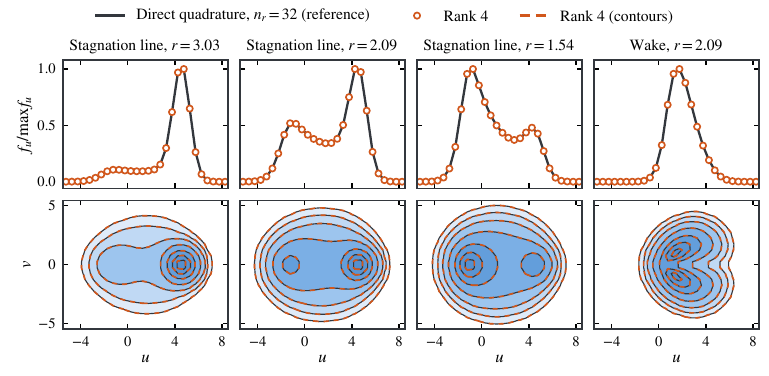}
\caption{Velocity distributions on the stagnation line and in the wake of the cylinder, averaged over the two cells adjacent to the axis. Notation as in
Figure~\ref{fig:shockf}.}\label{fig:cylf}
\end{figure}

The last problem combines a bow shock, a Knudsen layer at the wall and a rarefied wake in a single flow. Neither the fields in
Figure~\ref{fig:cylinder} nor the profiles in Figure~\ref{fig:cylline} show a visible difference between rank four and the
reference, although the distributions in Figure~\ref{fig:cylf} are far from equilibrium. On the stagnation line they are bimodal, with one peak formed by free-stream
molecules near $u=4.6$ and one by molecules reemitted from the wall near $u=-1$, whose relative weight is reversed as the wall is approached, and in the wake the streams from both sides of the cylinder form two lobes
in $v$. Even for these distributions the relative error of $f_u$ for rank four remains below $5\times10^{-6}$ at all four positions, and the iteration converges in 1248 steps for all three methods.

\subsection{Efficiency and discretization errors}\label{sec:eff}
\begin{table}[htbp]
\caption{Computing time and relative $L^2$ differences with respect to the direct quadrature with $n_r=32$. The last row of each
problem gives the change caused by another discretization parameter at rank six.}\label{tab:flows}
\centering\footnotesize\setlength{\tabcolsep}{3pt}
\begin{tabular*}{\linewidth}{@{\extracolsep{\fill}}llrrrrrr@{}}
\toprule
Problem & Method & Time (h) & Speedup & $\rho$ & $u$ & $T$ & $q_x$\\\midrule
Shock & Direct & 47.89 & 1.00 & --- & --- & --- & ---\\
 & Rank 6 & 9.49 & 5.05 & $\e{3.4}{-10}$ & $\e{7.8}{-10}$ & $\e{2.3}{-9}$ & $\e{1.3}{-8}$\\
 & Rank 4 & 6.28 & 7.62 & $\e{4.1}{-8}$ & $\e{6.2}{-8}$ & $\e{1.3}{-7}$ & $\e{6.2}{-7}$\\
 & Grid $64\times48^2$ & 1.80 & --- & $\e{7.9}{-4}$ & $\e{1.1}{-3}$ & $\e{2.4}{-3}$ & $\e{1.4}{-2}$\\\midrule
Cavity & Direct & 12.51 & 1.00 & --- & --- & --- & ---\\
 & Rank 6 & 2.59 & 4.82 & $\e{9.1}{-12}$ & $\e{1.9}{-10}$ & $\e{4.6}{-12}$ & $\e{2.4}{-9}$\\
 & Rank 4 & 1.81 & 6.93 & $\e{2.3}{-9}$ & $\e{9.2}{-8}$ & $\e{1.3}{-9}$ & $\e{6.0}{-7}$\\
 & $M=192$ & 6.01 & --- & $\e{2.5}{-7}$ & $\e{3.6}{-6}$ & $\e{7.6}{-8}$ & $\e{2.6}{-5}$\\\midrule
Cylinder & Direct & 43.04 & 1.00 & --- & --- & --- & ---\\
 & Rank 6 & 10.02 & 4.30 & $\e{4.3}{-9}$ & $\e{4.7}{-10}$ & $\e{2.1}{-9}$ & $\e{6.6}{-9}$\\
 & Rank 4 & 7.36 & 5.85 & $\e{1.0}{-6}$ & $\e{2.3}{-7}$ & $\e{9.9}{-7}$ & $\e{2.3}{-6}$\\
 & $M=192$ & 20.87 & --- & $\e{1.3}{-5}$ & $\e{1.4}{-5}$ & $\e{7.2}{-5}$ & $\e{2.8}{-4}$\\
\bottomrule
\end{tabular*}
\end{table}

Table~\ref{tab:flows} collects the computing times and errors of the three problems. The low-rank method reduces the computing time of the complete
solver by factors of $4.3$ to $5.1$ for rank six and $5.9$ to $7.6$ for rank four, somewhat below the ratios $5.3$ and $8$ of the number of
transforms because part of the operations does not depend on the kernel; repeated timings on identical
nodes and the convergence histories are given in the supplementary material. These speedups are conservative, since the direct quadrature is kept at 32 radial nodes on all grids. If the number of nodes is chosen for a prescribed
accuracy, it has to grow with the velocity grid, whereas the rank does not (Table~\ref{tab:vscan}). The radial approximation does not limit the accuracy, since in all three flows the heat-flux error at rank four is at least 40 times smaller than the change caused by the velocity grid or the
direction rule.
\section{Conclusions}\label{sec:concl}
We have proved that the radial kernel of homogeneous non-cutoff collision kernels, including those of all inverse-power-law
potentials, is uniformly approximated with relative error $\eps$ by
$O(\log^2(1/\eps))$ separated terms. The weighted singular values consequently decay root-exponentially, with
constants that depend only on the scattering law. The same decay holds for variable hard and soft sphere kernels. Estimates for the collision multiplier turn it into
an error bound for the collision operator in terms of the rank. The number of radial terms in a fast spectral
method is thereby governed by the scattering law instead of the resolution of the radial quadrature.

The method modifies only a precomputed matrix of the size of the radial quadrature, and between four and ten terms per
direction are sufficient for the IPL kernels at the accuracies considered. For shock distributions this reduces the number of transforms by factors
of four to eight compared with the smallest direct quadrature that meets the same tolerance. Complete flow computations are accelerated by factors of four to eight at ranks six and four, with a
compression error that is small compared with that of the velocity grid or of the direction rule.

Two limitations of the analysis indicate directions for further work. The constants in the bounds are not explicit, and the theory presupposes homogeneity, so that potentials with an attractive well are covered only by the numerical evidence for the Lennard-Jones
operator, which has not yet been used in flow computations. On the computational side, the flow results isolate the effect of the
radial approximation within first-order transport schemes and are not a validation against experiments or particle simulations.
Since the radial cost is now independent of the grid, the direction quadrature determines the remaining cost, and the rapid decay of the singular values suggests a further reduction by a resolution adapted to each term.
\begingroup
\footnotesize
\providecommand{\doi}[1]{\href{https://doi.org/#1}{doi:\nolinkurl{#1}}}

\endgroup
\end{document}